\documentclass[reqno]{amsart}
\usepackage{amscd}
\usepackage[dvips]{graphics}
\usepackage{color,amsfonts,amssymb,amsmath,indentfirst,amsthm,mathrsfs,lmodern}
\usepackage{bm}
\usepackage{mathtools}
\usepackage{verbatim}
\usepackage{hyperref}
\def\beq{\begin{equation}}
\def\eeq{\end{equation}}
\def\ba{\begin{array}}
\def\ea{\end{array}}

\def \ds{\displaystyle}

\allowdisplaybreaks[4]

\numberwithin{equation}{section}
\newenvironment{abs}{\textbf{Abstract}\mbox{  }}{ }
\newenvironment{key words}{\textbf{Keywords}\mbox{  }}{ }
\newtheorem*{theorem*}{Theorem A}
\newtheorem{theorem}{Theorem}[section]
\newtheorem{lemma}[theorem]{Lemma\hspace*{0.1em}}

\newtheorem{proposition}[theorem]{Proposition\hspace*{0.1em}}

\newtheorem{remark}[theorem]{Remark\hspace*{0.1em}}
\renewenvironment{proof}{{\noindent\textbf{Proof.}}}{\hspace*{0.1em}\hfill$\Box$}

\begin{document}

\title[Improved Sobolev inequality]{Improved $L^p$-Sobolev inequality on  $\mathbb{R}^n$ }
\author[Y. Han, X. Wang, S. Yuan]{Yazhou Han, Xinyue Wang and Shuang Yuan}
\address{Yazhou Han, Department of Mathematics, College of Science, China Jiliang University, Hangzhou, Zhejiang, 310018, P. R. China}
\email{yazhou\_han@msn.com}

\address{Xinyue Wang, School of Mathematics and Statistics, Shaanxi Normal University, Xi'an, Shaanxi, 710119, P. R. China}

\email{wangxinyue12022@snnu.edu.cn}

\address{Shuang Yuan, School of Mathematics and Statistics, Shaanxi Normal University, Xi'an, Shaanxi, 710119, P. R. China}

\email{yuanshuang@snnu.edu.cn}

\medskip

\maketitle

\footnotetext{The manuscript was completed in March 2026.}

\noindent
\begin{abs}
By the concentration compactness principle, we establish a class of improved inequalities
\begin{equation*}
\left( \int_{\mathbb{R}^n}|u|^{p^*}dx \right)^{\frac{p}{p^*}}\leq \Big(\frac{K_{n,p}^p}{2^{p/n}} +\epsilon\Big)\int_{\mathbb{R}^n}|\nabla u|^{p}dx +C(\epsilon)\int_{\mathbb{R}^n}\frac{|u|^{p}}{\left(1+|x|^{p/(p-1)}\right)^p}dx
\end{equation*}
for any $\epsilon>0$, $u
\in\mathcal{D}^{1,p}(\mathbb{R}^n)$
under the constraints
\begin{equation*}
\int_{\mathbb{R}^n} \frac{2x_i}{1+|x|^2} |u|^{p^*}dx=\int_{\mathbb{R}^n}\frac{1-|x|^2}{1+|x|^2}|u|^{p^*}dx=0,\quad i=1,2,\cdots,n, 
\end{equation*}
where $1<p<n$, $p^*=\frac{np}{n-p}$ and $C(\epsilon)>0$ is a constant. 
Noting $\frac{K_{n,p}^p}{2^{p/n}}<K_{n,p}^p$, we apply the improved inequality and present a new proof for the attainability of the sharp constant of classical Sobolev inequality. 
Moreover, we classify the extremal functions of the classical Sobolev inequality for the case $p=2$ by  an alternative method. Our method only relies on translation and dilation, and is rearrangement free. So, it can be applied on noncommutative geometry, such as Heisenberg type groups.
\end{abs}\\
\begin{key words} 
Sobolev inequality, Hardy inequality, best constant, extremal function.
\end{key words} 
\indent

\section{Introduction}

Given $1< p<n$ and 
    $$\mathcal{D}^{1,p}(\mathbb{R}^n)= \left\{f\in L^{\frac{np}{n-P}}(\mathbb{R}^{n}):\nabla f\in L^{2}(\mathbb{R}^{n})\right\}.$$  
The classical Sobolev inequality states that
\begin{equation}\label{Sobolev ineq}
\big(\int_{\mathbb{R}^n}|u|^{p^*}dx\big)^\frac1{p^*}
\leq K_{n,p}\big(\int_{\mathbb{R}^n}|\nabla u|^p dx\big)^\frac1{p}
\end{equation}
holds for any $u\in \mathcal D^{1,p}(\mathbb{R}^n)$, where $p^*=\frac{np}{n-p}$ 
and the sharp constant $K_{n,p}$ is
\begin{equation}\label{sharp const}
    K_{n,p}=\pi^{-\frac 12}n^{-\frac 1p}\left(\frac{p-1}{n-p}\right)^{1-1/p}\left(\frac{\Gamma(n)\Gamma(1+n/2)}{\Gamma(n/p)\Gamma(1+n-n/p)}\right)^{1/n}.
\end{equation}
Sobolev \cite{So1963} established inequality \eqref{Sobolev ineq} by Hardy-Littlewood-Sobolev inequality.  Aubin \cite{A1976} and Talenti \cite{T1976} showed the sharp constant $K_{n,p}$  by rearrangement technique and  Bliss' lemma, respectively. Moreover,  $K_{n,p}$ is attained by the extremal functions
\begin{equation}\label{extremal function}
    u=\Big(\frac{1}{a+b|x|^{p/(p-1)}}\Big)^{\frac{n-p}p},
\end{equation}
where $a, b$ are positive constants.

The Sobolev inequality \eqref{Sobolev ineq} plays an important role  in analysis and geometry. Sharp constants play an essential role because they contain geometric
and probabilistic information. For example, when $p=2$, \eqref{Sobolev ineq} is conformal invariant and plays an important role in conformal geometry, such as Yamabe problem, prescribing curvature problem, etc.

Usually, the conformal Sobolev inequality with $p=2$ is written as
\begin{equation}\label{Sobolev ineq-2}
  S_n \left( \int_{\mathbb{R}^n}|u|^{2^*} dx \right)^{2/2^*} \leq \int_{\mathbb{R}^n}|\nabla u|^2 dx, \quad \forall u\in \mathcal{D}^{1,2}(\mathbb{R}^n),\  n\geq 3,
\end{equation}
 where the sharp constant $S_n^{-1}=K_{n,2}^2$. By the method of moving planes (see \cite{CGS1989, GNN1979}) and the method of moving spheres (see \cite{Li2004,Li-Zhu1995}), all nonnegative extremal functions, up to a constant multiple, have the form $$ U_{\lambda,y}(x)=\lambda^{(n-2)/2}U(\lambda(x-y)), $$
where $U(x)=\big(\frac{2}{1+|x|^2}\big)^{(n-2)/2}$, $\lambda>0$ and $y\in\mathbb{R}^n$. Hence, $U_{\lambda,y}(x)$ satisfies the following Euler-Lagrange equation
\begin{equation}\label{eq extremal-2}
    -\Delta U_{\lambda,y}(x)=\frac{n(n-2)}4 U_{\lambda,y}(x)^{\frac{n+2}{n-2}},
\end{equation}
which can also be regarded as the following eigenvalue problem
\begin{equation}\label{eigenvalue}
    -\Delta \varphi=\lambda U_{\lambda,y}^{2^*-2}\varphi.
\end{equation}
From \cite{BE1991}, we know that $\frac{n(n-2)}4$ is the first eigenvalue with eigenspace spanned by $U_{\lambda,y}$, and the second eigenvalue is $\frac{n(n+2)}4$ with eigenspace spanned by $\{\partial_\lambda U_{\lambda,y},\partial_y U_{\lambda,y}\}$. So, $U_{\lambda,y}$ satisfies
\begin{equation}\label{balance condition}
    \int_{\mathbb{R}^n} U_{\lambda,y}^{2^*-1}\varphi_2dx=0,
\end{equation}
where $\varphi_2\in \{\partial_\lambda U_{\lambda,y},\partial_y U_{\lambda,y}\}$. A interesting  question arises: \textbf{is the condition \eqref{balance condition} sufficient?} Namely, must an extremal function $u$ of \eqref{Sobolev ineq-2} satisfying condition \eqref{balance condition} necessarily be a multiple of $U_{\lambda,y}$? In this paper, we will introduce a new and simpler method to answer the above question.

\medskip

Define
    $$ \begin{cases}  w_i(x)=\frac{2}{n-2}\frac{\partial}{\partial y_i} U_{\lambda,y}(x)\Bigr|_{\lambda=1,y=0} =U(x)\cdot\frac{2x_i}{1+|x|^2},\  i=1,2,\cdots,n,\\[2mm]
    w_{n+1}(x)=-\frac{2}{n-2}\frac{\partial}{\partial \lambda} U_{\lambda,y}(x)\Bigr|_{\lambda=1,y=0} = U(x)\cdot\frac{1-|x|^2}{1+|x|^2}. \end{cases} $$
It is easy to check that
\begin{equation}\label{orthogonal condition-2}
    \int_{\mathbb{R}^n} U^{2^*-1} w_i dx=\int_{\mathbb{R}^n} U^{2^*}\frac{w_i}{U}dx=0,\quad i=1,2,\cdots,n+1.
\end{equation}
Inspired by \cite{A1976,A1998,Hang-Wang2022}, we will establish the following improved Sobolev inequality.
\begin{theorem}\label{Thm Improved Sob}
If $u\in \mathcal{D}^{1,p}(\mathbb{R}^n)$ satisfies
\begin{equation}\label{1-moment}
\int_{\mathbb{R}^n} \frac{w_i}{U} |u|^{p^*}dx=0,\quad i=1,2,\cdots,n+1,
\end{equation}
then for any $\epsilon>0$, there exists a positive constant $C(\epsilon)$ such that
\begin{equation}\label{Improved-ineq}
\left( \int_{\mathbb{R}^n}|u|^{p^*}dx \right)^{\frac{p}{p^*}}\leq \Big(\frac{K_{n,p}^p}{2^{p/n}} +\epsilon\Big)\int_{\mathbb{R}^n}|\nabla u|^{p}dx +C(\epsilon)\int_{\mathbb{R}^n}\frac{|u|^{p}}{\left(1+|x|^{p/(p-1)}\right)^p}dx.
\end{equation}
\end{theorem}

\begin{remark}
When $p=2$, by stereographic projection, \eqref{Improved-ineq} is equivalent to the inequality on $\mathbb{S}^n$ obtained by Aubin (see Theorem 2.45 of \cite{A1998}). 
\end{remark}

From the concentration-compactness principle \cite{BTW1996,Lions3,Lions4}, we know that the limit of a minimizing sequence in the measure sense will be a function adding some Dirac measures. 
Since the fact $\frac{K_{n,p}^p}{2^{p/n}}<K_{n,p}^p$ can rule out the occurrence of the atomic point and as an application of the improved inequality \eqref{Improved-ineq}, 
we give a more efficient proof for the attainability of sharp constant $K_{n,p}$ (see Theorem \ref{thm existence}).

\medskip

Following, we will give a positive answer for the question rasised before.

\begin{theorem}\label{lem key}
Assume that  $u\in \mathcal{D}^{1,2}(\mathbb{R}^n)$ is an extremal function of \eqref{Sobolev ineq-2}. If $u$ satisfies
  \begin{equation}\label{mass condition}
    \int_{\mathbb{R}^n} \frac{w_i}{U}|u|^{2^*}dx=0, i=1,2,\cdots,n+1,
  \end{equation}
then
\begin{equation}\label{reverse Hardy}
  n(n-2) \int_{\mathbb{R}^n} \frac{u^2}{(1+|x|^2)^2}dx \geq \int_{\mathbb{R}^n} |\nabla u|^2 dx.
\end{equation}
Thus, there exists some constant $k\in\mathbb R$ such that $u=kU$.
\end{theorem}

Moreover, we classify all extremal function of \eqref{Sobolev ineq-2} in $\mathcal{D}^{1,2}(\mathbb{R}^n)$ by a new method. In fact, after the action of conformal transformation, we prove the uniqueness of extremal functions satisfying \eqref{mass condition}. 

\begin{theorem}\label{thm main}
If  $u\in \mathcal{D}^{1,2}(\mathbb{R}^n)$ be any extremal function of \eqref{Sobolev ineq-2}, then

$(i)$ There exist some $\lambda_0>0$ and $y_0\in \mathbb{R}^n$ such that
$u_{\lambda_0,y_0}(x)=\lambda_0^{\frac{n-2}{2}}u(\lambda_0(x-y_0))$ satisfies condition \eqref{mass condition}; 

$(ii)$ $u_{\lambda_0,y_0}(x)$ is still an extremal function of \eqref{Sobolev ineq-2}; 

$(iii)$ There exists some constant $k$ such that $u_{\lambda_0,y_0}(x)=kU(x).$ In other words, 
$$u(x)=kU_{\lambda_1,y_1}(x)$$
with $\lambda_1=\lambda_0^{-1},\ y_1=-\lambda_0y_0$.
\end{theorem}

In the proof of attainability and the classification, for applying the improved inequality \eqref{Improved-ineq} and the rigid result of classification (Theorem \ref{lem key}), we construct a conformal transformation given as $(i)$ of Theorem \ref{thm main} (see Lemma \ref{Bd-lem}), which only relies on two conformal transformations: translation and dilation. Thus, our method is independent of the geometric properties of sphere $\mathbb{S}^n$. Moreover, the method is rearrangement free. Accordingly, we will apply the method on more general setting, such as Heisenberg group, Siegel upper half space and Heisenberg type groups.

The paper is organized as follows. In Section \ref{Sec preliminary}, we show the compact embedding (Proposition \ref{Hardy-prop}) and discuss the orthogonality condition \eqref{1-moment}. Combining the concentration compactness principle, we establish the improved Sobolev inequalities (Theorem \ref{Thm Improved Sob}) and prove the attainability of $K_{n,p}$ (Theorem \ref{thm existence}) in Section \ref{sec improv}. Lastly, Section \ref{Sec classify} is devoted to the proof of Theorem \ref{lem key} and Theorem \ref{thm main}.

\section{Preliminaries}\label{Sec preliminary}

In this section, we present some preliminary knowledge. For the sake of clarity, we will divide it into two parts.

\subsection{Hardy type inequality and compact embedding}
First, we recall the Picone's identity established by W. Allegretto and Y. Huang  \cite{AH1998}.
\begin{proposition}[Picone's identity, Theorem 1.1 in \cite{AH1998}] \label{Pro Picone}
    Let $v>0, u \geq 0$ be differentiable. Denote
    \begin{align*}
        & L(u,v)=|\nabla u|^p +(p-1)\frac{u^p}{v^p}|\nabla v|^p-p\frac{u^{p-1}}{v^{p-1}}\nabla u \cdot |\nabla v|^{p-2}\nabla v,\\
        & R(u,v)=|\nabla u|^p-\nabla(\frac{u^p}{v^{p-1}}) \cdot |\nabla v|^{p-2} \nabla v.
    \end{align*}
    Then
    $$ L(u,v)=R(u,v).$$
    Moreover, $L(u,v)\geq 0$, and $L(u,v)=0$ a.e. in $\Omega$ if and only if $\nabla(u/v)=0$ a.e. in $\Omega$, i.e. $u=kv$ for some constant $k$ in each component of $\Omega$.
\end{proposition}

\begin{proposition}
\label{Hardy-prop}
(1) \textbf{Hardy type inequality}: for any $u\in \mathcal D^{1,p}(\mathbb{R}^n)$, it holds
\begin{equation}\label{Hardy ineq}
  n\left(\frac{n-p}{p-1}\right)^{p-1}\int_{\mathbb{R}^n} \frac{|u|^p}{\left(1+|x|^{p/(p-1)}\right)^p} dx
  \leq \int_{\mathbb{R}^n}|\nabla u|^p dx.
\end{equation}
Equality holds if and only if $u=k\left(1+|x|^{p/(p-1)}\right)^{1-n/p}$ for some constant $k$.

(2) The embedding $\mathcal{D}^{1,p} \hookrightarrow L^p(\mathbb{R}^n, 1/(1+|x|^{\frac{p}{p-1}})^p dx)$ is compact.
\end{proposition}
\begin{proof}
(1) Let 
$$v(x)=\left(1+|x|^{p/(p-1)}\right)^{1-n/p}$$
 be the extremal function of \eqref{Sobolev ineq}   and satisfy  Euler-Lagrange equation of \eqref{Sobolev ineq} 
$$-\Delta_p v =-\operatorname{div}(|\nabla v|^{p-2}\nabla v)=n\left(\frac{n-p}{p-1}\right)^{p-1} |v|^{p^*-2}v.$$
By the divergence theorem and Proposition \ref{Pro Picone}, it holds for any nonnegative $u\in C_0^\infty(\mathbb{R}^n)$ that
\begin{align*}
  0\leq & \int_{\mathbb{R}^n} |\nabla u|^pdx-\int_{\mathbb{R}^n} \nabla(\frac{u^p}{v^{p-1}})|\nabla v|^{p-2}\nabla vdx \\
  =& \int_{\mathbb{R}^n} |\nabla u|^pdx+\int_{\mathbb{R}^n} \frac{u^p}{v^{p-1}} \operatorname{div}(|\nabla v|^{p-2}\nabla v)dx\\
  =& \int_{\mathbb{R}^n}|\nabla u|^pdx-n\left(\frac{n-p}{p-1}\right)^{p-1}\int_{\mathbb{R}^n} \frac{u^p}{\left(1+|x|^{p/(p-1)}\right)^p}dx.
\end{align*}
Through a density argument, we can complete the proof of (1). 

(2) Let $\{u_k\}\subset \mathcal D^{1,p}(\mathbb{R}^n)$ be a bounded sequence. By the Rellich-Kondrachov compactness theorem, there exists a subsequence (still denoted by $\{u_k\}$) and some $u\in \mathcal D^{1,p}(\mathbb{R}^n)$ such that, as $k\to +\infty$,
\begin{align*}
    & u_k \rightharpoonup u\quad \text{weakly in } \mathcal{D}^{1,p}(\mathbb{R}^n),\\
    & u_k \to u \quad \text{in } L^p(\Omega),
\end{align*}
where $\Omega\subset\mathbb{R}^n$ is a bounded open set with $C^1$ boundary. Then, 
\begin{eqnarray}
\int_{|x|< R}\frac{|u_k-u|^p}{\big(1+|x|^{\frac{p}{p-1}}\big)^p}dx\leq \int_{|x|< R}|u_k-u|^p dx\rightarrow0, \quad\text{as }k\to\infty.
\end{eqnarray}
By the H\"{o}lder inequality, it holds that
\begin{align}
\int_{|x|>R}\frac{|u_k-u|^p}{\big(1+|x|^{\frac{p}{p-1}}\big)^p}dx \leq & \|u_k-u\|_{L^{p^*}(\mathbb R^n)}^p\left(\int_{|x|>R} \frac{dx}{\big(1+|x|^{\frac{p}{p-1}}\big)^{n}} \right)^{\frac{p}{n}} 
\leq CR^{-\frac{p}{p-1}}.
\end{align}
By now, through choosing first $R$ large and then $k$ large, we can prove
$$\int_{\mathbb R^n}\frac{|u_k-u|^p}{\big(1+|x|^{\frac{p}{p-1}}\big)^p}dx\to 0,\quad\text{as }k\to\infty.$$
\end{proof}

\subsection{Discussion of the condition \eqref{1-moment}}
Define the transform $\Phi: \mathbb{R}^n\rightarrow \mathbb{R}^{n+1}$ as
\begin{equation}\label{transform stereographic}
    \Phi(x):=\left(\frac{w_1}{U}, \frac{w_2}{U}, \cdots, \frac{w_{n+1}}{U}\right).
\end{equation}
Then
$$ \Phi(x)= \left( \frac{2x_1}{1+|x|^2},\cdots,\frac{2x_n}{1+|x|^2},\frac{1-|x|^2}{1+|x|^2} \right) $$
and $|\Phi(x)|=1$.

We also define the operator $T_{\lambda,y}: L^{p^*}(\mathbb{R}^n) \to L^{p^*}(\mathbb{R}^n)$ by
$$T_{\lambda,y}(u)(x):=\lambda^{\frac{n-p}{p}}u(\lambda(x-y))$$
for $\lambda>0$ and $y\in\mathbb{R}^n$.

\begin{lemma}\label{Bd-lem}
For any $u\in L^{p^*}(\mathbb{R}^n)$, there exist $\lambda_0>0$ and $y_0\in\mathbb R^n$ such that
\begin{equation}\label{Bd-condition}
\int_{\mathbb R^n}\Phi(x)\left|T_{\lambda_0,y_0}(u)\right|^{p^*}(x) dx=0.
\end{equation}
\end{lemma}
\begin{proof}
If $u=0$, it is obvious that \eqref{Bd-condition} holds.     
For $u\neq 0$, we may assume without loss of generality that $\int_{\mathbb{R}^n} |u|^{p^*}dx=1$.

For any $x\in\mathbb{R}^n$, define the transform
$$ T: (0,1)\times \mathbb{S}^n\ni r(\xi,\xi_{n+1}) \mapsto (\eta,\eta_{n+1})\in \mathbb{S}^{n} $$
as
$$ T(r(\xi,\xi_{n+1});x): =\begin{cases}
    \Phi\Big(\frac{x}{-\ln(1-r)}+\frac{\xi}{1+\xi_{n+1}}\Big), & \text{if }(\xi,\xi_{n+1})\neq  \mathfrak{S},\\
    \mathfrak{S}, & \text{if }(\xi,\xi_{n+1})=\mathfrak{S},
\end{cases}$$
where $(\xi,\xi_{n+1}),(\eta,\eta_{n+1})\in\mathbb{R}^n\times\mathbb{R}$ are unit vectors and $\mathfrak{S}=(0,\cdots,0,-1)$ is the south pole of $\mathbb{S}^n$. It is easy to prove that $T$ is continuous. 

In the following, we shall show that the $\mathbb{R}^{n+1}$-valued function
$$ F(r(\xi,\xi_{n+1})): =
    \int_{\mathbb{R}^n} T(r(\xi,\xi_{n+1});x) \left|u(x)\right|^{p^*} dx,\quad 0<r<1, (\xi,\xi_{n+1}) \in \mathbb{S}^n $$
has a zero. First, since, as $r\to 0^+$,
$$ T(r(\xi,\xi_{n+1});x) \to \mathfrak{S}\quad \text{a.e. in } \mathbb{R}^n,$$
we know that $F$ is continuous on the unit ball $B_1$ of $\mathbb{R}^{n+1}$ by the dominated convergence theorem. Since
\[\lim\limits_{r\to 1^-} T(r(\xi,\xi_{n+1});x)= (\xi,\xi_{n+1}),\] 
it holds that 
$$\lim\limits_{r\to 1^-} F(r(\xi,\xi_{n+1}))=(\xi,\xi_{n+1}).$$ 
Namely, $F$ is continuous on $\overline{B_1}$ and $F\big|_{\partial B_1}=Id$. 

Next, write
    $$ H(s,r(\xi,\xi_{n+1})):=sr(\xi,\xi_{n+1})+(1-s) F(r(\xi,\xi_{n+1})).$$
Obviously, $H$ is continuous in $[0,1]\times\overline{B_1}$ and
    $$ H(s,1(\xi,\xi_{n+1}))= (\xi,\xi_{n+1})\neq 0,\quad \forall (\xi,\xi_{n+1})\in \partial B_1,~ s\in[0,1] .$$
By the homotopy invariance,
\begin{align*}
    \deg(F,B_1,0)=\deg(H(0,\cdot),B_1,0)=\deg(H(1,\cdot),B_1,0)=\deg(Id,B_1,0) =1,
\end{align*}
which implies by the Brouwer degree theory that $F$ has a zero $ r_0(\xi,\xi_{n+1})_0 \in \overline{B_1}$.

By the definition of $F$, we know that $r_0\neq 0,1$ and $(\xi,\xi_{n+1})_0\neq\mathfrak{S}$. Let $\lambda_0=-\ln(1-r_0)$ and $y_0=\Phi^{-1}((\xi,\xi_{n+1})_0)$. Then, $\lambda_0\in(0,+\infty)$, $y_0\in\mathbb{R}^n$ and
\begin{align*}
    F(r_0(\xi,\xi_{n+1})_0)=& \int_{\mathbb{R}^n} T(r_0(\xi,\xi_{n+1})_0;x) \left|u(x)\right|^{p^*} dx\\
    =& \int_{\mathbb{R}^n} \Phi\Big(\frac{x}{\lambda_0}+y_0\Big) \left|u(x)\right|^{p^*} dx \\
    =& \int_{\mathbb R^n}\Phi(x)\left|T_{\lambda_0,y_0}(u)\right|^{p^*}(x) dx=0.
\end{align*}
The lemma is complete.
\end{proof}

\section{Improved $L^p$ Sobolev inequality}\label{sec improv}

 In this section, we show the improved $L^p$ Sobolev inequality, that is, we prove Theorem \ref{Thm Improved Sob}. Moreover, we present a simpler proof for the attainability of sharp constant $K_{n,p}$.
 
\subsection{Improved $L^p$ Sobolev inequality}
 We first recall the concentration compactness principle on unbounded domain established in \cite{BTW1996, Lions3}.

\begin{proposition}[Lemma I.1 in \cite{Lions3}, Lemma 3.3 in \cite{BTW1996}]\label{pro CC-1}
    Let $\{u_k\}\subset \mathcal{D}^{1,p}(\mathbb{R}^n) $ be a bounded sequence converging weakly to some $u$, such that $|\nabla u_k|^p, |u_k|^{p^*}$ converges weakly in the sense of measure to some bounded nonnegative measure $\mu, \nu$ on $\mathbb{R}^n$, respectively. 
    Define
    \begin{align}
  	& \nu_\infty:= \lim_{R\to+\infty} \varlimsup_{k\to+\infty} \int_{|x|>R} |u_k|^{p^*} dx, \label{def infty-1}\\
  	& \mu_\infty:= \lim_{R\to+\infty} \varlimsup_{k\to+\infty} \int_{|x|>R} |\nabla u_k|^{p} dx. \label{def-infty-2}
   \end{align}
  Then there exist an at most countable set $J$ and three families $\{x_j\}_{j\in J}\subset\mathbb{R}^n$(of distinct points) and $\{\mu_j\}_{j\in J},\{\nu_j\}_{j\in J}\subset(0,+\infty)$ such that\\[2mm]  
\indent $(i)$~ $ \displaystyle \varlimsup_{k\to\infty} \int_{\mathbb{R}^n} |u_k|^{p^*}dx= \int_{\mathbb{R}^n} |u|^{p^*}dx+\sum_{j\in J} \nu_j +\nu_\infty; $
 
$(ii)$~ $  \displaystyle \varlimsup_{k\to\infty} \int_{\mathbb{R}^n} |\nabla u_k|^{p}dx \geq \int_{\mathbb{R}^n} |\nabla u|^pdx +\sum_{j\in J} \mu_j+\mu_\infty; $

$(iii)$~ $\nu=|u|^{p^*}+\sum_{j\in J} \nu_j\delta_{x_j}$\quad and \quad $\mu\geq |\nabla u|^p+\sum_{j\in J} \mu_j\delta_{x_j};$

$(iv)$~ $\displaystyle \nu_j^{p/p^*}\leq K_{n,p}^p \mu_j,\ j\in J$\quad and \quad $\nu_\infty ^{p/p^*}\leq K_{n,p}^p \mu_\infty$.
\end{proposition}

 Based on the above concentration compactness principle, we can show 
\begin{lemma}\label{lem-Improv-1}
Suppose that a bounded sequence $\{u_k\}\subset \mathcal{D}^{1,p}(\mathbb{R}^n)$ satisfies 
    $\|u_k\|_{L^{p^*}}=1$,  
    $ \int_{\mathbb{R}^n} \Phi(x) |u_k|^{p^*} dx=0$  
    and  
    $$ u_k \rightharpoonup 0\quad \text{ weakly in } \mathcal{D}^{1,p}(\mathbb{R}^n),$$
    then there exist an at most countable set $J$ and two families $\{x_j\}_{j\in J}\subset\mathbb{R}^n$(of distinct points) and $\{\nu_j\}_{j\in J}\subset(0,+\infty)$ such that
    \begin{equation}\label{formula improv-1}
        \sum_{j\in J}\nu_j +\nu_\infty=1
    \end{equation}
    and
    \begin{align}
        & \sum_{j\in J} \frac{w_i}{U}\Big|_{x=x_j}\nu_j=0,\quad i=1,2,\cdots,n, \label{formula improv-2}\\
        & \sum_{j\in J}\frac{w_{n+1}}{U}\Big|_{x=x_j} \nu_j -\nu_\infty=0, \label{formula improv-3}
    \end{align}
    where $\nu_\infty$ is defined as \eqref{def infty-1}. 
\end{lemma}
\begin{proof}
Obviously, \eqref{formula improv-1} can be deduced by $(i)$ of Proposition \ref{pro CC-1}. 

For $R>1$, let $\psi_R\in C^1(\mathbb{R}^n)$ be such that 
\begin{equation*}
  \psi_R =
\begin{cases}
  0,&\quad |x|<R,\\
  1,&\quad |x|>R+1,\\
\end{cases}     
\end{equation*}
and $0\leq \psi_R(x)\leq 1$ on $\mathbb{R}^n$. For any bounded $f\in C^\infty(\mathbb{R}^n)$, since
    \begin{align*}
        \lim_{k\to+\infty}\int_{\mathbb{R}^n} (1-\psi_R)f|u_k|^{p^*}dx = \sum_{j\in J} (1-\psi_R(x_j)) f(x_j)\nu_j,
    \end{align*}
 we have
    \begin{align*}
        \varlimsup_{k\to+\infty}\int_{\mathbb{R}^n} f|u_k|^{p^*}dx
        = & \lim_{k\to+\infty}\int_{\mathbb{R}^n} (1-\psi_R)f|u_k|^{p^*}dx +\varlimsup_{k\to+\infty}\int_{\mathbb{R}^n} \psi_R f|u_k|^{p^*}dx\\
        =&  \sum_{j\in J} (1-\psi_R(x_j)) f(x_j)\nu_j +\varlimsup_{k\to+\infty}\int_{\mathbb{R}^n} \psi_R f|u_k|^{p^*}dx.
    \end{align*}
    If $\lim_{|x|\to +\infty} f(x)=A$, then for any $\epsilon>0$, there exists some $R_0>0$ such that
    $$ |f(x)-A|\leq \epsilon, \quad \forall |x|\geq R_0. $$
    If $R>R_0$,
    $$ (A-\epsilon)\int_{\mathbb{R}^n} \psi_R|u_k|^{p^*}dx<\int_{\mathbb{R}^n} \psi_Rf(x)|u_k|^{p^*}dx \leq (A+\epsilon) \int_{\mathbb{R}^n} \psi_R|u_k|^{p^*}dx, $$
    which implies
    \begin{align*} 
        (A-\epsilon)\varlimsup_{k\to +\infty} \int_{\mathbb{R}^n} \psi_R|u_k|^{p^*}dx\leq & \varlimsup_{k\to +\infty} \int_{\mathbb{R}^n} \psi_Rf(x)|u_k|^{p^*}dx\\ 
        \leq & (A+\epsilon) \varlimsup_{k\to +\infty} \int_{\mathbb{R}^n} \psi_R|u_k|^{p^*}dx
    \end{align*}
    and by the arbitrariness of $\epsilon$,
    $$ \lim_{R\to+\infty} \varlimsup_{k\to +\infty} \int_{\mathbb{R}^n} \psi_Rf(x)|u_k|^{p^*}dx = A \lim_{R\to +\infty} \varlimsup_{k\to +\infty} \int_{\mathbb{R}^n} \psi_R|u_k|^{p^*}dx =A\nu_\infty. $$
    Moreover,
    \begin{align*}
        &\varlimsup_{k\to+\infty}\int_{\mathbb{R}^n} f|u_k|^{p^*}dx\\
        =&\lim_{R\to +\infty} \varlimsup_{k\to+\infty} \int_{\mathbb{R}^n} f|u_k|^{p^*}dx \\
        = & \lim_{R\to +\infty} \lim_{k\to+\infty} \int_{\mathbb{R}^n} (1-\psi_R) f|u_k|^{p^*}dx +\lim_{R\to +\infty} \varlimsup_{k\to+\infty} \int_{\mathbb{R}^n} \psi_R f|u_k|^{p^*}dx\\
        =& \lim_{R\to +\infty} \sum_{j\in J} (1-\psi_R(x_j)) f(x_j)\nu_j + A\nu_\infty\\
        =& \sum_{j\in J} f(x_j)\nu_j + A\nu_\infty.
    \end{align*}
Then we arrive at \eqref{formula improv-2} and \eqref{formula improv-3} by letting $f=\frac{w_{i}}{U} (1\leq i\leq n)$ and $f=\frac{w_{n+1}}{U}$, respectively. 
The proof is complete.    
\end{proof}

\medskip

Define the set
\begin{equation*}\label{set} 
    \mathcal{M}^c(\mathbb{R}^n\cup\{\infty\})=\left\{\{\nu_j\}_{j=1}^{+\infty}\left| \begin{aligned} & \nu_j\geq 0, \sum_{j=1}^{+\infty} \nu_j=1 \text{ and there exists a family }\\[-3mm] &\{x_j\}_{j=1}^{+\infty}\subset \mathbb{R}^n\cup\{\infty\} \text{ such that } \sum_{j=1}^{+\infty} \Phi(x_j)\nu_j=0 \end{aligned} \right. \right\}.
\end{equation*}
For $0<\theta<1$, write
$$ \Theta(1,\theta,n)=\inf\Big\{\sum_{j=1}^{+\infty} \nu_j^\theta: \{\nu_j\}_{j=1}^{+\infty} \subset \mathcal{M}^c(\mathbb{R}^n\cup\{\infty\}) \Big\}.$$

\begin{lemma}\label{lem-Improv-2}
    $\Theta(1,\theta,n)=2^{1-\theta}$ and $\Theta(1,\theta,n)$ is achieved if and only if $(\nu_1,\nu_2,\cdots)=(\frac 12, \frac 12, 0,0,\cdots)$ after permutation. Moreover, any pair of points $\xi,\eta \in \mathbb{R}^n\cup\{\infty\}$ satisfy $\frac 12 \Phi(\xi)+\frac 12\Phi(\eta)=0$ if and only if $\{\xi,\eta\}=\{0,\infty\}$ or $\xi=-\frac{\eta}{|\eta|^2}$.
\end{lemma}
\begin{proof}
Let any two families $\{\nu_j\}_{j=1}^{+\infty}$ and $\{x_j\}_{j=1}^{+\infty}$ satisfy the definition  of $\mathcal{M}^c(\mathbb{R}^n\cup\{\infty\})$. In view of the stereographic projection between $\mathbb{S}^n$ and $ \mathbb{R}^n\cup\{\infty\}$, we can construct a probability measure $\nu$ on $\mathbb{S}^n$ supported on $\{\Phi(x_j)\}_{j=1}^{+\infty}$, satisfying 
    $$\nu(\Phi(x_j))=\nu_j,\qquad j=1,2,\cdots.$$
Using the result of Proposition 3.1 in \cite{Hang-Wang2022}, it holds that $\Theta(1,\theta,n)=2^{1-\theta}$ and $\Theta(1,\theta,n)$ is achieved if and only if $(\nu_1,\nu_2,\cdots)=(\frac 12, \frac 12, 0,0,\cdots)$ after permutation.

For any $\xi,\eta \in \mathbb{R}^n\cup\{\infty\}$ satisfying $\frac 12 \Phi(\xi)+\frac 12\Phi(\eta)=0$, at least one of the two points is not the origin. If $\xi=0$, 
    $$ (0,\cdots,0,1)+\Phi(\eta)=0$$
and then $\eta=\infty$. If $\xi\neq 0$ and $\eta\neq 0$, then
    $$\frac{2\xi}{1+|\xi|^2} + \frac{2\eta}{1+|\eta|^2}=0\quad \text{and} \quad \frac{1-|\xi|^2}{1+|\xi|^2} +\frac{1-|\eta|^2}{1+|\eta|^2}=0,$$
which implies $\xi=-\frac{\eta}{|\eta|^2}$.

If $\{\xi,\eta\}=\{0,\infty\}$ or $\xi=-\frac{\eta}{|\eta|^2}$, it is obvious that $\frac 12 \Phi(\xi)+\frac 12\Phi(\eta)=0$.
\end{proof}

\medskip

\textbf{Proof of Theorem \ref{Thm Improved Sob}.}\ 
Suppose that \eqref{Improved-ineq} is false, then for any $k\in\mathbb{N}$,
we can find a nonnegative function $u_k\in \mathcal D^{1,p}(\mathbb{R}^n)$ satisfying \eqref{1-moment} such that $\|u_k\|_{L^{p^*}}=1$ and
\begin{equation}\label{formula improv-4}
\|u_k\|_{L^{p^*}}^p
> \alpha\|\nabla u_k\|_{L^{p}}^p +k\int_{\mathbb{R}^n}\frac{u_k^{p}}{(1+|x|^{\frac{p}{p-1}})^p}dx,
\end{equation}
where $\alpha= \frac{K_{n,p}^p}{\Theta(1,\frac{n-p}{n},n)} +\epsilon$. 
Obviously, we have $\|\nabla u_k\|_{L^{p}}^p\leq\frac{1}{\alpha}$ and
$$\int_{\mathbb{R}^n}\frac{u_k^{p}}{(1+|x|^{\frac{p}{p-1}})^p}dx\leq\frac{1}{k}\rightarrow 0\quad \text{ as } k\rightarrow\infty.$$
Then the sequence $\{u_k\}\subset \mathcal{D}^{1,p}(\mathbb{R}^n)$ is bounded and
    $$ u_k\to 0\quad \text{pointwise a.e. in } \mathbb{R}^n, $$
which implies that there exists a subsequence (still denoted by $\{u_k\}$) satisfying the conditions of  Lemma \ref{lem-Improv-1}. Thus, there exists at most countable set $J$ and two families $\{x_j\}_{j\in J}$ of distinct points in $\mathbb{R}^n$, $\{\nu_j\}_{j\in J}\subset(0,+\infty)$ such that
\begin{equation*}
    \sum_{j\in J}\nu_j +\nu_\infty=1
\end{equation*}
and
\begin{align*}
    & \sum_{j\in J} \frac{w_i}{U}\Big|_{x=x_j}\nu_j=0,\quad i=1,2,\cdots,n, \\ 
    & \sum_{j\in J}\frac{w_{n+1}}{U}\Big|_{x=x_j} \nu_j -\nu_\infty=0. 
\end{align*}
That is $\{\nu_\infty\}\cup \{\nu_j\}_{j\in J} \in \mathcal{M}^c(\mathbb{R}^n\cup\{\infty\})$. Choosing $\theta=\frac{n-p}{n}=\frac{p}{p^*}$, it follows from Proposition \ref{pro CC-1} that
\begin{align*}
    \Theta(1,\theta,n)\leq & \nu_\infty^{p/p^*} +\sum_{j\in J} \nu_j^{p/p^*} \leq K_{n,p}^p \Big(\mu_\infty+\sum_{j\in J} \mu_j\Big)\\
    \leq & K_{n,p}^p \varlimsup_{k\to +\infty} \int_{\mathbb{R}^n} |\nabla u_k|^p dx \leq \frac{K_{n,p}^p}{\alpha}.
\end{align*}
Hence,
$$ \alpha\leq \frac{K_{n,p}^p}{\Theta(1,\theta,n)}, $$
which contradicts the choice of $\alpha$ in \eqref{formula improv-4}. We finish the proof.
 \qed
 
\begin{remark}
The following two interesting  questions can  be arisen, which will be considered in our forthcoming papers.

    (1) As in \cite{Hang-Wang2022}, we can conjecture the constant $\frac{K_{n,p}^p}{2^{p/n}}$ is almost sharp in the following sense.  Namely, if there exist $a,b\in\mathbb{R}$ such that
    $$\left( \int_{\mathbb{R}^n}|u|^{p^*}dx \right)^{\frac{p}{p^*}}\leq a\int_{\mathbb{R}^n}|\nabla u|^{p}dx +b\int_{\mathbb{R}^n}\frac{|u|^{p}}{\left(1+|x|^{p/(p-1)}\right)^p}dx$$
    holds for any $u\in\mathcal{D}^{1,p}(\mathbb{R}^n)$ satisfying \eqref{1-moment}, then $a\geq \frac{K_{n,p}^p}{2^{p/n}}$.

    (2) Moreover, as in \cite{A1976}, we may claim that sharp improved Sobolev inequality holds. Namely, there exists some positive constant $C$ such that 
    $$\left( \int_{\mathbb{R}^n}|u|^{p^*}dx \right)^{\frac{p}{p^*}}\leq \frac{K_{n,p}^p}{2^{p/n}}\int_{\mathbb{R}^n}|\nabla u|^{p}dx +C\int_{\mathbb{R}^n}\frac{|u|^{p}}{\left(1+|x|^{p/(p-1)}\right)^p}dx$$
    holds for any $u\in\mathcal{D}^{1,p}(\mathbb{R}^n)$ satisfying \eqref{1-moment}.
\end{remark}

\subsection{Attainability of sharp constant $K_{n,p}$} The extremal problem of \eqref{Sobolev ineq} can be defined as
\begin{equation}\label{extremal prob}
K_{n,p}^{-p}=\inf\Big\{\int_{\mathbb{R}^n} |\nabla u|^p dx : u\in \mathcal D^{1,p}(\mathbb{R}^n),~ \int_{\mathbb{R}^n} |u|^{p^*}dx=1\Big\}.
\end{equation}
From the improved Sobolev inequality above, we give an alternative proof of the attainability of sharp constant $K_{n,p}$. 

\begin{theorem}\label{thm existence}
There exists some $u\in\mathcal{D}^{1,p}(\mathbb{R}^n)$ such that
$$ K_{n,p}^{-p}= \int_{\mathbb{R}^n} |\nabla u|^p dx\quad \text{ and } \quad \int_{\mathbb{R}^n} |u|^{p^*}dx=1. $$
\end{theorem}

\begin{proof}
Let $\{u_k\}$ be a minimizing sequence with
$$\displaystyle \|u_k\|_{L^{p^*}(\mathbb R^n)}=1,~ \int_{\mathbb R^n} |\nabla u_k|^p dx\rightarrow K_{n,p}^{-p}\quad\text{as }k\to+\infty.$$

Using Lemma \ref{Bd-lem}, there exist $\lambda_k>0$ and $y_k\in\mathbb R^n$ such that 
$$\ds \|T_{\lambda_k,y_k}(u_k)\|_{L^{p^*}(\mathbb R^n)}=1, \  \int_{\mathbb R^n} |\nabla T_{\lambda_k,y_k}(u_k)|^p dx\rightarrow K_{n,p}^{-p}$$
 and
$$ \int_{\mathbb{R}^n} \frac{w_i}{U} \left|T_{\lambda_k,y_k}(u_k)\right|^{p^*}dx =0,\quad i=1,2,\cdots, n+1.$$ 
For simplicity, we still denote the sequence $\{T_{\lambda_k, y_k}(u_k)\}$ by $\{u_k\}$. 
By the reflexivity and Proposition \ref{Hardy-prop}, there exists a subsequence (still denoted by $\{u_k\}$) and some function $u\in \mathcal{D}^{1,p}(\mathbb{R}^n)$ such that, as $k\to +\infty$,
\begin{align*}
    & u_k\rightharpoonup u\quad \text{weakly in}\quad \mathcal{D}^{1,p}(\mathbb R^n),\\
    &\int_{\mathbb{R}^n} \frac{|u_k-u|^p}{(1+|x|^\frac{p}{p-1})^p}dx \rightarrow 0,
\end{align*}
which implies
$$ u_k\to u \quad \text{pointwise a.e. in} \mathbb{R}^n.$$

Next, we claim $\|u\|_{L^{p^*}(\mathbb R^n)}=1$. In fact, using the improved Sobolev inequality \eqref{Improved-ineq}, we obtain
\begin{align*}
K_{n,p}^{-p} &=\lim_{k\rightarrow +\infty}\int_{\mathbb R^n} |\nabla u_k|^p dx\\
&\geq \lim_{k\rightarrow +\infty}\Big[(2^{p/n}K_{n,p}^{-p}-\varepsilon) \|u_k\|_{L^{p^*}(\mathbb R^n)}^p -C(\varepsilon)\int_{\mathbb R^n}\frac{|u_k|^p}{(1+|x|^{\frac{p}{p-1}})^p}dx\Big]\\
&=2^{p/n}K_{n,p}^{-p}-\varepsilon -C(\varepsilon) \int_{\mathbb R^n}\frac{|u|^p}{(1+|x|^{\frac{p}{p-1}})^p}dx,\quad\forall\varepsilon>0,
\end{align*}
which implies that $$C(\varepsilon) \int_{\mathbb R^n}\frac{|u|^p}{(1+|x|^{\frac{p}{p-1}})^p}dx \geq K_{n,p}^{-p}(2^{p/n}-1)-\varepsilon >0$$ for sufficiently small $\varepsilon > 0$. Hence, 
one has $u\neq 0$ and $\int_{\mathbb R^n} |u|^{p^*}dx>0$.

Using the concentration compactness principle (see Proposition \ref{pro CC-1}), it holds
\begin{equation*}
1=\lim_{k\to+\infty}\int_{\mathbb R^n}|u_k|^{p^*}dx=\int_{\mathbb R^n}|u|^{p^*}dx+\sum_{j}\nu_j+\nu_{\infty},   
\end{equation*}
which implies
\begin{equation*}
\int_{\mathbb R^n}|u|^{p^*}dx\leq 1, \quad\nu_j\leq 1, \quad\nu_{\infty}\leq 1. 
\end{equation*}
On the other hand, since
\begin{align*}
K_{n,p}^{-p} =& \lim_{k\rightarrow +\infty}\int_{\mathbb R^n} |\nabla u_k|^p dx\geq\int_{\mathbb R^n}|\nabla u|^pdx+\sum_{j}\mu_j+\mu_{\infty}\nonumber\\
\geq & K_{n,p}^{-p}\left(\|u\|_{L^{p^*}(\mathbb R^n)}^p+\sum_{j}\nu_j^{p/p^*}+\nu_{\infty}^{p/p^*}\right)\nonumber\\
\geq& K_{n,p}^{-p}\left(\|u\|_{L^{p^*}(\mathbb R^n)}^{p^*}+\sum_{j}\nu_j+\nu_{\infty}\right)\nonumber\\
=& K_{n,p}^{-p}\lim_{k\to+\infty}\|u_k\|_{L^{p^*}(\mathbb R^n)}^{p^*}=K_{n,p}^{-p},
\end{align*}
it follows that at most one of the terms $\|u\|_{L^{p^*}(\mathbb R^n)}, \nu_{\infty}, \nu_j\ ( j\in J)$ is different from $0$. Since $\|u\|_{L^{p^*}(\mathbb R^n)}>0$, we conclude
$$\|u\|_{L^{p^*}(\mathbb R^n)}=1,\ \nu_{\infty}=0,\ \nu_j=0,\ j\in J.$$ 

From the weak lower semicontinuity of the norm, we have
$$\ds K_{n,p}^{-p} \leq \int_{\mathbb R^n} |\nabla u|^p dx\leq \varliminf_{k\to+\infty} \int_{\mathbb R^n} |\nabla u_k|^p dx=K_{n,p}^{-p}.$$
Hence, $K_{n,p}^{-p}=\int_{\mathbb R^n} |\nabla u|^pdx$ and $u$ is an extremal function of \eqref{extremal prob}. The proof is complete.
\end{proof}

\section{Proof of Theorem \ref{lem key} and Theorem \ref{thm main}}\label{Sec classify}

 
\textbf{Proof of Theorem \ref{lem key}.} Without loss of generality, we assume $\|u\|_{L^{2^*}(\mathbb R^n)}$ $=1$. By the second variation of the quotient $\frac{\int_{\mathbb{R}^n} |\nabla u|^2 dx}{\bigl(\int_{\mathbb{R}^n} |u|^{2^*} dx\bigr)^{(n-2)/n}}$ around $u$, we have
\begin{align}\label{second variation}
  \int_{\mathbb{R}^n} |\nabla v|^2dx -\frac{n+2}{n-2} \int_{\mathbb{R}^n} |\nabla u|^2 dx \int_{\mathbb{R}^n} u^{2^*-2}v^2dx\geq 0
\end{align}
for any $v\in \mathcal{D}^{1,2}(\mathbb{R}^n)$ satisfying $\int_{\mathbb{R}^n} u^{2^*-1}vdx=0$.

Noting \eqref{mass condition}, we choose $v=u\cdot \frac{w_i}{U}$, sum over $i$ and obtain
\begin{align}
   & \sum_{i=1}^{n+1}\int_{\mathbb{R}^n} u^{2^*-2}(u\cdot \frac{w_i}{U})^2dx=\int_{\mathbb{R}^n} u^{2^*}dx=1 \label{sum1}\\
   \intertext{and}
   & \sum_{i=1}^{n+1}\int_{\mathbb{R}^n} |\nabla(u\cdot \frac{w_i}{U})|^2dx = \int_{\mathbb{R}^n} |\nabla\frac{u}{U}|^2 U^2 dx + \sum_{i=1}^{n+1} \int_{\mathbb{R}^n} \nabla(\frac{u^2}{U^2}w_i)\cdot \nabla w_i dx \nonumber\\
   =& \int_{\mathbb{R}^n} |\nabla u|^2dx -\frac{n(n-2)}4 \int_{\mathbb{R}^n} u^2 U^{\frac{4}{n-2}} dx - \sum_{i=1}^{n+1} \int_{\mathbb{R}^n} \frac{u^2}{U^2}w_i \cdot \Delta w_i dx \nonumber\\
   =& \int_{\mathbb{R}^n} |\nabla u|^2dx +n \int_{\mathbb{R}^n} u^2 U^{\frac{4}{n-2}} dx.\label{sum2}
\end{align}
Substituting \eqref{sum1} and \eqref{sum2} into \eqref{second variation}, we have 
\begin{align*}
    \int_{\mathbb{R}^n} |\nabla u|^2dx +n \int_{\mathbb{R}^n} u^2 U^{\frac{4}{n-2}} dx-\frac{n+2}{n-2} \int_{\mathbb{R}^n} |\nabla u|^2 dx\geq0,
\end{align*}
which implies \eqref{reverse Hardy}.

Combining Proposition \ref{Hardy-prop}, we know that $u$ is an extremal function of Hardy inequality \eqref{Hardy ineq}. Consequently, there exists some constant $k$ such that $u=kU$. 
\qed

\medskip

\textbf{Proof of Theorem \ref{thm main}.} Part $(i)$ is the result of Lemma \ref{Bd-lem} with $p=2$ and Part $(ii)$ can be proved by a direct computation. Applying the Theorem \ref{lem key}, we have Part $(iii)$ and complete the proof.
\qed

\bigskip
\noindent {\bf Acknowledgements}

This project is supported by the National Natural Science Foundation of China (Grant No. 12471109, 12141105).


\begin{thebibliography}{a}\small

\bibitem{AH1998} W. Allegretto and Y. X. Huang, A Picone's identity for the $p$-Laplacian and applications, \textsl{Nonlinear Analysis: TMA}, 12(7): 819-830, 1998.

\bibitem{A1976} T. Aubin, Probl\`{e}mes isop\'{e}rim\'{e}triques et espaces de Sobolev, \textsl{J. Diff. Geom.}, 11: 573-598, 1976.

\bibitem{A1998} T. Aubin, Some nonlinear problems in Riemannian geometry, Springer-Verlag, Berlin, 1998.

\bibitem{Be1993} W. Beckner, Sharp Sobolev inequalities on the sphere and the Moser-Trudinger inequality, \textsl{Ann. Math.}, 138: 213-242, 1993.

\bibitem{BTW1996} A. K. Ben-Naoum, C. Troestler and M. Willem, Extrema problems with critical Sobolev exponents on unbounded domains, \textsl{Nonlinear Analysis: TMA}, 26(4): 823-833, 1996.

\bibitem{BE1991} G. Bianchi and H. Egnell, A note on the Sobolev Inequality, \textsl{J. Funct. Anal.}, 100(1): 18-24, 1991.

\bibitem{BFM2013} T. P. Branson, L. Fontana and C. Morpurgo, Moser-Trudinger and Beckner-Onofri's inequalities on the CR sphere, \textsl{Ann. Math.}, 177: 1-52, 2013.

\bibitem{CGS1989} L. Caffarelli, B. Gidas and J. Spruck, Asymptotic symmetry and local behavior of semilinear equations with critical Sobolev growth, \textsl{Comm. Pure Appl. Math.}, 42: 271-297, 1989.

\bibitem{Evans2010} L. C. Evans, Partial Differential Equations, Second Edition, Amer. Math. Soc., 2010.

\bibitem{Frank-Lieb2012a} R. L. Frank and  E. H. Lieb, Sharp constants in several inequalities on the Heisenberg group, \textsl{Ann. Math.}, 176: 349-381, 2012.

\bibitem{Frank-Lieb2012b}  R. L. Frank and E. H. Lieb,  A new, rearrangement-free proof of the sharp Hardy-Littlewood-Sobolev inequality, \textsl{Operator Theory: Advances and Applications}, 219: 55-67, 2012.

\bibitem{GNN1979} B. Gidas, W. Ni and L. Nirenberg, Symmetry and related properties via the maximum principle, \textsl{Comm. Math. Phys.}, 68: 209-243, 1979.

\bibitem{HW2022} F. Hang and X. Wang, A simpler proof of Frank and Lieb's sharp inequalitiy on the Heisenberg group, arXiv:2211.10301v2 [math.AP]

\bibitem{Hang-Wang2022} F. Hang and X. Wang, Improved Sobolev inequality under constraints, \textsl{Int. Math. Res. Not.}, 2022(14): 10822-10857, 2022.

\bibitem{HL1928} G. H. Hardy and J. E. Littlewood, Some properties of fractional integrals I., \textsl{Math. Z.}, 27: 565-606, 1928.

\bibitem{HL1930} G. H. Hardy and J. E. Littlewood, On certain inequalities connected with the calculus of variations, \textsl{J. Lond. Math. Soc.}, 5: 34-39, 1930.

\bibitem{Li2004} Y. Y. Li, Remark on some conformally invariant integral equations: the method of moving spheres, \textsl{J. Eur. Math. Soc.}, 6: 153-180, 2004.

\bibitem{Li-Zhu1995} Y. Y. Li and M. Zhu, Uniqueness theorems through the method of moving spheres, \textsl{Duke Math. J.}, 80: 383-417, 1995.

\bibitem{Lieb1983} E. H. Lieb, Sharp constants in the Hardy-Littlewood-Sobolev and related inequalities, \textsl{Ann. Math.}, 118: 349-374, 1983.

\bibitem{Lieb-Loss} E. H. Lieb and M. Loss, Analysis, Second Edition, Amer. Math. Soc., 2001. 

\bibitem{Lions3} P. L. Lions, The concentration-compactness principle in the calculus of variations. The limit case, Part 1, \textsl{Rev. Mat. Iberoamericana}, 1: 145-201, 1985.

\bibitem{Lions4} P. L. Lions, The concentration-compactness principle in the calculus of variations. The limit case, Part 2, \textsl{Rev. Mat. Iberoamericana}, 1: 45-121, 1985.

\bibitem{Mazya2011} V. Maz’ya, Sobolev Spaces, second edition, Springer, 2011.

\bibitem{Obata1971} M. Obata, The conjectures on conformal transformations of Riemannian manifolds, \textsl{J. Diff. Geom.}, 6: 247-258, 1971.

\bibitem{R1971} G. Rosen, Minimum value for $c$ in the Sobolev inequality $||\phi^3|| \le c||\nabla \phi||^3$, \textsl{SIAM J. Appl. Math.}, 21: 30-32,  1971.

\bibitem{So1963} S. L. Sobolev, On a theorem of functional analysis, \textsl{Mat. Sb. (N.S.)}, 4: 471-496, 1938. A. M. S. Transl. Ser. 2, 34: 39-68, 1963.

\bibitem{T1976} G. Talenti, Best constant in Sobolev inequality, \textsl{Ann. Mat. Pure Appl.}, 110: 353-372, 1976.


\bibitem{Willem1996} M. Willem, Minimax Theorems, Birkh\"{a}user, Boston, 1996.

\bibitem{Yan2025} Z. Yan, Improved Sobolev inequalities on CR sphere, \textsl{Calc. Var. Partial Differ. Equ.},  64(2): article 70, 2025.

\bibitem{Yang2023} Q. Yang, The optimal constant in the $L^2$ Folland-Stein inequality on the H-type group, \textsl{J. Funct. Anal.}, 286: 110209, 2024.

\end{thebibliography}
\end{document}